\documentclass{amsart}

\usepackage{amssymb,mathtools,booktabs}

\newtheorem{theorem}{Theorem}[section]
\newtheorem{lemma}[theorem]{Lemma}
\newtheorem{proposition}[theorem]{Proposition}
\newtheorem{corollary}[theorem]{Corollary}
\theoremstyle{remark}
\newtheorem{remark}[theorem]{Remark}
\numberwithin{equation}{section}

\newcommand{\D}{\mathbb{D}}
\newcommand{\NN}{\mathbb{N}_0}
\newcommand{\Om}{\Omega}
\DeclareMathOperator{\Div}{div}
\DeclareMathOperator{\curl}{curl}
\newcommand{\kess}{\kappa_{\mathrm{ess}}}
\newcommand{\Id}{\mathrm{Id}}
\newcommand{\tr}{\mathsf{T}}

\begin{document}

\title[The inf-sup constant on regular polygons]{The inf-sup constant of the divergence on regular polygons}

\author{Xuefeng Liu}
\address{Department of Information and Sciences, Tokyo Woman's Christian University,
2-6-1 Zempukuji, Suginami-ku, Tokyo 167-8585, Japan}
\email{xfliu@lab.twcu.ac.jp}
\thanks{The author was supported by JSPS KAKENHI Grant Numbers 26K22276, JP24K00538,
and 26H02490.}

\subjclass[2020]{Primary 35P15; Secondary 76D07, 30H20, 30C30, 65N30}
\keywords{Inf-sup constant, LBB condition, Friedrichs inequality, Cosserat spectrum,
Bergman space, Schwarz--Christoffel map, Schur test}

\date{}

\begin{abstract}
We prove that the inf-sup constant $\beta$ of the divergence on a regular convex
$N$-gon with interior angle $\omega_N=(1-2/N)\pi$ satisfies
$\beta^2=\frac12-\frac{\sin\omega_N}{2\omega_N}$. This value is the bottom of the
essential spectrum of the Cosserat operator, so no Cosserat eigenvalue lies below it.
In particular $\beta^2=\frac12-\frac1\pi$ for the square; whether this upper bound is
attained had been left open by Costabel, Crouzeix, Dauge and Lafranche. The proof maps the polygon
conformally onto the disk and writes the Friedrichs form as an infinite matrix whose
nonzero entries are moments of an explicit positive measure. Each residue block of this
matrix factors through the corresponding moment space; averaging the two index shifts in
each block reduces the sharp norm bound to a telescoping Schur estimate. We also show
that the infimum is not attained and that minimizing pressures can be chosen to
concentrate at any prescribed vertex.
\end{abstract}

\maketitle

\section{Introduction and main result}\label{sec:intro}
Let $\Om\subset\mathbb{R}^2$ be a bounded domain. Throughout, $(\cdot,\cdot)$ and
$\|\cdot\|$ denote the inner product and norm of $L^2(\Om)$ (applied componentwise to
vector fields), $L^2_0(\Om)$ is the space of real-valued square-integrable functions with
mean zero, and $H^1_0(\Om)^2$ consists of real vector fields. The inf-sup constant of the
divergence is
\begin{equation}\label{eq:beta}
\beta(\Om):=\inf_{0\ne q\in L^2_0(\Om)}\ \sup_{0\ne v\in H^1_0(\Om)^2}
\frac{(q,\Div v)}{\|\nabla v\|\,\|q\|}.
\end{equation}
The condition $\beta(\Om)>0$ is the Ladyzhenskaya--Babu\v{s}ka--Brezzi (LBB) condition. The
value of $\beta(\Om)$ enters the stability of solutions of the Stokes equations and of
their numerical approximations \cite[Sect.~1]{CCDL}, where the discrete inf-sup condition
of mixed finite element methods is the counterpart of $\beta(\Om)>0$.
Let $A^2(\Om)$ be the Bergman space of (complex-valued) holomorphic functions in
$L^2(\Om)$ and $A^2_0(\Om):=\{f\in A^2(\Om):\int_\Om f\,dA=0\}$. The
\emph{Friedrichs constant} of $\Om$ in its Bergman-space form is
\begin{equation}\label{eq:kappa}
\kappa(\Om):=\sup_{0\ne f\in A^2_0(\Om)}\frac{\bigl|\int_\Om f^2\,dA\bigr|}{\int_\Om|f|^2\,dA}.
\end{equation}
The classical Friedrichs constant $\Gamma(\Om)$ is the smallest constant such that
$\|h\|^2\le\Gamma\|g\|^2$ for all $h+ig\in A^2_0(\Om)$ with $h,g$ real
\cite[(2.5)]{CD}; cf.\ \cite[(1.1)--(1.2)]{HP}. For bounded planar domains, Costabel and
Dauge \cite[Thm.~2.1 and (2.4)]{CD} proved $\beta(\Om)^{-2}=\Gamma(\Om)+1$; this identity
goes back to Horgan and Payne \cite[Sect.~5, (5.4)]{HP}, who obtained it for simply
connected domains under additional regularity assumptions (see \cite[Sect.~2.5]{CD}). The
two constants are related by $\kappa=(\Gamma-1)/(\Gamma+1)$. Indeed, for
$f=h+ig\in A^2_0(\Om)$ we have $\operatorname{Re}\int_\Om f^2\,dA=\|h\|^2-\|g\|^2$, and
replacing $f$ by $e^{i\theta}f$ shows that $\kappa(\Om)$ is the supremum of
$(\|h\|^2-\|g\|^2)/(\|h\|^2+\|g\|^2)$, an increasing function of $\|h\|^2/\|g\|^2$.
Consequently
\begin{equation}\label{eq:betakappa}
\beta(\Om)^2=\frac{1}{1+\Gamma(\Om)}=\frac{1-\kappa(\Om)}{2}.
\end{equation}
On a polygon with corner openings $\omega_j$, the essential spectrum of the Cosserat
operator $\Div\Delta^{-1}\nabla$ on $L^2_0(\Om)$ has the bottom $\frac12-\frac{\kess}{2}$,
where
\begin{equation}\label{eq:kess}
\kess:=\max_j\frac{|\sin\omega_j|}{\omega_j},
\end{equation}
by \cite[Thm.~3.3]{CCDL}. (For convex polygons, as here, all $\sin\omega_j>0$.) Since
$\beta^2$ is the bottom of the whole spectrum \cite[(1.5)]{CCDL},
$\beta^2\le\frac12-\frac{\kess}{2}$, that is, $\kappa\ge\kess$. This bound was proved by
Stoyan \cite[p.~249]{Stoyan} from the continuous spectrum of the corresponding
Friedrichs eigenvalue problem \cite{Friedrichs1937}; see also \cite[Remark~3.4]{CCDL} and
\cite[Sect.~7]{CD}. For the square it gives $\beta\le\sqrt{1/2-1/\pi}=0.426251\ldots$
\cite[p.~249]{Stoyan}. The bound is not always attained: for the rectangle
$(0,1)\times(0,\frac12)$, whose corners are those of a square, an explicit quasimode
yields $\beta^2<\frac12-\frac1\pi$ \cite[Sect.~5.1, (5.3)]{CCDL}. For the square itself,
Costabel, Crouzeix, Dauge and Lafranche state that it is unknown whether the inequality is
an equality or strict, and report numerical evidence for equality \cite[Sect.~1]{CCDL};
they note that equality had already been conjectured in \cite{Stoyan}. Costabel and Dauge
describe equality as the current conjecture \cite[Sect.~7]{CD}.
Verified computations enclose the square value in an interval of length less than
$6.3\cdot10^{-6}$ that contains $\sqrt{1/2-1/\pi}$, but they cannot decide the question
\cite{Liu}. Zsupp\'an \cite{Zsuppan} studied the Cosserat spectrum of conformal images of
the disk. He derived the matrix representation used below, computed its coefficients for
the square, and used the rotational symmetry of regular polygons to show that some
Cosserat eigenvalues are multiple \cite[Examples~3--4, Thm.~19]{Zsuppan}. He did not
determine the inf-sup constant of these domains.

We settle the question for all regular convex polygons.

\begin{theorem}\label{thm:main}
Let $P_N$ be a regular convex $N$-gon, $N\ge3$, with interior angle
$\omega_N:=(1-\frac2N)\pi$. Then
\begin{equation}\label{eq:main}
\kappa(P_N)=\frac{\sin\omega_N}{\omega_N},\qquad
\beta(P_N)^2=\frac12-\frac{\sin\omega_N}{2\omega_N}=\frac12-\frac{N\sin(2\pi/N)}{2\pi(N-2)}.
\end{equation}
\end{theorem}

Since all corners of $P_N$ have the opening $\omega_N$, \eqref{eq:main} says
$\kappa(P_N)=\kess$: the square of the inf-sup constant equals the bottom of the
essential spectrum, and there is no Cosserat eigenvalue below it. Corollary~\ref{cor:attain}
adds that $\beta(P_N)^2$ is not an eigenvalue either: the infimum in \eqref{eq:beta} is
not attained. By Remark~\ref{rem:minseq}, minimizing sequences may be chosen to
concentrate at any vertex.
Remark~\ref{rem:rect} contrasts this with rectangles, where $\beta^2$ can be an isolated
eigenvalue below the essential spectrum. For
the square, $\beta(P_4)=\sqrt{1/2-1/\pi}=0.4262512332\ldots$; Table~\ref{tab:values}
lists further values. As $N\to\infty$, $\beta(P_N)^2=\frac12-\frac1N+O(N^{-2})$,
consistent with the value $\beta^2=\frac12$ of the disk.

\begin{table}[t]
\caption{Values from Theorem~\ref{thm:main}, rounded to ten significant digits.}\label{tab:values}
\begin{tabular}{rlll}
\toprule
$N$ & $\omega_N/\pi$ & $\beta(P_N)^2$ & $\beta(P_N)$\\
\midrule
3 & $1/3$ & $0.08650332843$ & $0.2941144818$\\
4 & $1/2$ & $0.1816901138$ & $0.4262512332$\\
5 & $3/5$ & $0.2477244238$ & $0.4977192218$\\
6 & $2/3$ & $0.2932516642$ & $0.5415271593$\\
7 & $5/7$ & $0.3257947169$ & $0.5707842998$\\
8 & $3/4$ & $0.3499472806$ & $0.5915634206$\\
\bottomrule
\end{tabular}
\end{table}

\subsection*{Outline of the proof}
The lower bound $\kappa(P_N)\ge\kess$ is known (see above; \cite{Liu} also gives a proof
by explicit corner trial functions). The content of Theorem~\ref{thm:main} is the upper
bound $\kappa(P_N)\le\kess$. The proof has four steps.
\begin{enumerate}
\item Section~\ref{sec:disk}: a conformal map to the disk turns $\kappa(P_N)$ into a
bilinear extremal problem for an infinite matrix $T$ on the orthogonal complement of one
vector $u$; see \eqref{eq:kappaT}. Rotational symmetry makes most entries of $T$ vanish.
\item Section~\ref{sec:moments}: the nonzero entries of $T$ are moments
$d_k=\int_0^1x^k\rho(x)\,dx$ of an explicit positive density $\rho$. The normalization of
$\rho$ comes from Euler's integral (Lemma~\ref{lem:euler}), and an elementary pointwise
bound on $\rho$ gives upper bounds for $d_k$.
\item Section~\ref{sec:schur}: each residue block of the compression
$S=(T_{mn})_{m,n\ge1}$ factors through the moment measure. Averaging the two index shifts
gives a symmetric matrix to which a single Schur estimate applies.
\item Section~\ref{sec:proof}: the bound for $S$ and the positivity of $T$ on a symmetry
subspace give $-c\le T\le c$ on $u^\perp$.
\end{enumerate}
Section~\ref{sec:attainment} uses a strict form of the moment bound to show that the
infimum is not attained.

Throughout, $N\ge3$ is fixed and
\begin{equation}\label{eq:sc}
s:=\frac1N\in\Bigl(0,\frac13\Bigr],\qquad
c:=\frac{\sin(2\pi s)}{\pi(1-2s)}=\frac{\sin\omega_N}{\omega_N}\in(0,1).
\end{equation}
The second expression for $c$ follows from $\pi(1-2s)=\omega_N$ and
$\sin(2\pi s)=\sin(\pi-2\pi s)=\sin\omega_N$.

\section{The disk matrix}\label{sec:disk}
Let $\D$ be the unit disk and $d\mu:=dA/\pi$, so that $\mu(\D)=1$. Let
\begin{equation}\label{eq:SC}
\Phi(z):=\int_0^z h(\zeta)\,d\zeta,\qquad h(z):=(1-z^N)^{-2s}\qquad(z\in\D),
\end{equation}
with the principal branch; it is well defined since $\operatorname{Re}(1-z^N)>0$ on
$\D$. This is the Schwarz--Christoffel map of a regular $N$-gon \cite{DT}. With prevertices
$z_k:=e^{2\pi ik/N}$, it has the form $\int\prod_k(1-\zeta/z_k)^{\alpha_k-1}d\zeta$, where
$\alpha_k\pi=\omega_N$ is the interior angle at every vertex, because
$1-z^N=\prod_{k=1}^N(1-z/z_k)$ and $\omega_N/\pi-1=-2s$. For completeness we verify
directly the properties that are used below.

\begin{lemma}\label{lem:SC}
$\Phi$ extends continuously to $\overline\D$ and maps $\D$ conformally onto the interior
$P_N$ of the regular convex $N$-gon with vertices $\Phi(z_k)=z_k\Phi(1)$,
$k=0,\ldots,N-1$, where $\Phi(1)=\int_0^1(1-t^N)^{-2s}\,dt>0$. Moreover
$\Phi(e^{2\pi i/N}z)=e^{2\pi i/N}\Phi(z)$.
\end{lemma}

\begin{proof}
Since $|h(z)|\le C\operatorname{dist}(z,\{z_k\})^{-2s}$ on $\D$ and $2s<1$, integrating along
segments gives $|\Phi(z)-\Phi(w)|\le C'|z-w|^{1-2s}$, so $\Phi$ extends continuously to
$\overline\D$. The rotation identity follows from $h(e^{2\pi i/N}z)=h(z)$. On the arc
$z=e^{i\theta}$, $0<\theta<2\pi/N$, we have
$1-z^N=2\sin(N\theta/2)\,e^{i(N\theta-\pi)/2}$ with $\sin(N\theta/2)>0$, so
\[
h(z)\,dz=\bigl(2\sin(N\theta/2)\bigr)^{-2s}e^{-is(N\theta-\pi)}\,ie^{i\theta}\,d\theta
=\bigl(2\sin(N\theta/2)\bigr)^{-2s}e^{i(\pi/2+\pi/N)}\,d\theta ,
\]
using $sN=1$. The argument is constant and the modulus is positive and integrable.
Hence $\Phi$ maps this arc monotonically onto the segment from $\Phi(1)$ to $\Phi(z_1)$,
which has direction $e^{i(\pi/2+\pi/N)}$. By the rotation identity, the $k$th arc is mapped onto
the segment from $z_k\Phi(1)$ to $z_{k+1}\Phi(1)$. Thus $\Phi$ maps $\partial\D$
homeomorphically, and counterclockwise, onto the boundary $\Gamma$ of the regular convex
$N$-gon with these vertices; the direction turns by $2\pi/N$ at each vertex, so the
interior angles are $\pi-2\pi/N=\omega_N$.

For $w_0\notin\Gamma$, the curves $\theta\mapsto\Phi(re^{i\theta})$ converge uniformly to
$\Phi|_{\partial\D}$ as $r\uparrow1$, so their winding numbers about $w_0$ equal that of
$\Gamma$, namely $1$ or $0$. By the argument principle, $\Phi-w_0$ has exactly one zero in
$\D$ if $w_0\in P_N$ and none if $w_0$ lies outside $\overline{P_N}$. A value
$w_0\in\Gamma$ cannot be taken in $\D$: by the open mapping theorem $\Phi$ would also take
values outside $\overline{P_N}$. Hence $\Phi$ is a bijection of $\D$ onto $P_N$. It is
conformal because $\Phi'=h\ne0$.
\end{proof}

Since \eqref{eq:kappa} is invariant under similarities, we may take $P_N=\Phi(\D)$.
For $f\in A^2(P_N)$ put
\begin{equation}\label{eq:g}
g:=(f\circ\Phi)\,h,\qquad\sigma:=\bar h/h .
\end{equation}
The pullback must preserve the area norm and also record the mean. Multiplication by
$\Phi'=h$ achieves both: the constant function $1$ on the polygon becomes $h$, so the
transformed mean-zero constraint will be orthogonality to $h$.

\begin{lemma}\label{lem:transfer}
The map $f\mapsto g$ is a bijection of $A^2(P_N)$ onto $A^2(\D)$, and for $f\in A^2(P_N)$
\begin{equation}\label{eq:transfer}
\begin{gathered}
\int_{P_N}f^2\,dA=\pi\int_\D g^2\sigma\,d\mu,\qquad
\int_{P_N}|f|^2\,dA=\pi\int_\D|g|^2\,d\mu,\\
\int_{P_N}f\,dA=\pi\int_\D g\,\bar h\,d\mu .
\end{gathered}
\end{equation}
Moreover $h\in A^2(\D)$ and $|\sigma|=1$.
\end{lemma}

\begin{proof}
Since $\Phi'=h$ has no zeros in $\D$, we have $f=(g/h)\circ\Phi^{-1}$, and $f$ is
holomorphic if and only if $g$ is. The change of variables $w=\Phi(z)$,
$dA(w)=|h(z)|^2\,dA(z)$, gives
$\int_{P_N}f^2\,dA=\int_\D(f\circ\Phi)^2h\bar h\,dA=\int_\D g^2\,\bar h/h\,dA$, while
$|f\circ\Phi|^2|h|^2=|g|^2$ and $(f\circ\Phi)|h|^2=g\bar h$ give the other two
identities. The second identity shows that $g\in L^2(\D)$ if and only if
$f\in L^2(P_N)$; for $f=1$ it gives $\int_\D|h|^2\,dA=|P_N|<\infty$.
\end{proof}

Write $\NN=\{0,1,2,\ldots\}$ and let $\delta_{mn}$ be the Kronecker delta. For
$m,n\in\NN$, polar coordinates $z=re^{i\theta}$ give
\begin{equation}\label{eq:polar}
\int_\D z^m\overline{z^n}\,d\mu
=\frac1\pi\int_0^1 r^{m+n+1}\,dr\int_0^{2\pi}e^{i(m-n)\theta}\,d\theta
=\frac{\delta_{mn}}{m+1},
\end{equation}
because the angular integral vanishes for a nonzero integer frequency and equals $2\pi$
when $m=n$. Hence $e_n(z):=\sqrt{n+1}\,z^n$, $n\in\NN$, is an orthonormal basis of
$A^2(\D)$ with respect to $\mu$. Define
\begin{equation}\label{eq:T}
T_{mn}:=\int_\D e_me_n\sigma\,d\mu\quad(m,n\in\NN),\qquad
d_k:=\int_\D z^{Nk}\sigma(z)\,d\mu(z)\quad(k\in\NN).
\end{equation}
On coefficient space we use $\langle a,b\rangle=\sum_n a_n\overline{b_n}$; $a^{\tr}$
denotes the transpose and $a^*$ the conjugate transpose. Let $u\in\ell^2(\NN)$ be the
coefficient vector of $h$, that is, $h=\sum_n u_ne_n$.

Two consequences of the disk representation are used separately. Rotation invariance
determines which pairs of monomials interact, while the identity $h\sigma=\bar h$ shows
that the direction removed by the mean-zero constraint is an eigenvector.

\begin{lemma}\label{lem:T}
The matrix $T$ is real and symmetric and defines a bounded self-adjoint operator on
$\ell^2(\NN)$ with $\|T\|\le1$. Its entries are
\begin{equation}\label{eq:Tpattern}
T_{mn}=\begin{cases}\sqrt{(m+1)(n+1)}\,d_k,& m+n=Nk,\\ 0,& N\nmid m+n.\end{cases}
\end{equation}
The vector $u$ is real, $u_0=1$, and $Tu=u$. For $g=\sum_na_ne_n\in A^2(\D)$,
\begin{equation}\label{eq:forms}
\int_\D g^2\sigma\,d\mu=a^{\tr}Ta,\qquad\int_\D|g|^2\,d\mu=\|a\|^2,\qquad
\int_\D g\,\bar h\,d\mu=\sum_na_nu_n .
\end{equation}
\end{lemma}

\begin{proof}
For finitely supported $a,b$ put $g_a:=\sum a_ne_n$. Since $|\sigma|=1$,
\[
\Bigl|\sum_{m,n}a_mb_nT_{mn}\Bigr|=\Bigl|\int_\D g_ag_b\sigma\,d\mu\Bigr|
\le\|g_a\|\,\|g_b\|=\|a\|\,\|b\|.
\]
Replacing $a$ by $\bar a$ gives the same bound for the
sesquilinear form $a^*Tb$, so $T$ extends to a bounded operator with $\|T\|\le1$. Since
$h$ has real Taylor coefficients, $h(\bar z)=\overline{h(z)}$ and
$\sigma(\bar z)=\overline{\sigma(z)}$; the substitution $z\mapsto\bar z$ shows
$T_{mn}=\overline{T_{mn}}$. Symmetry is clear, and a real symmetric bounded matrix is
self-adjoint. With $\zeta:=e^{2\pi i/N}$ we have $h(\zeta z)=h(z)$, and the
rotation-invariant substitution $z\mapsto\zeta z$ gives $T_{mn}=\zeta^{m+n}T_{mn}$,
which is \eqref{eq:Tpattern}. The coefficients of $h$ are real and $u_0=h(0)=1$. To
compute $Tu$, replace $h$ by its partial sums $h_L$: this changes
$\int_\D e_mh\sigma\,d\mu$ by at most $\|e_m\|\,\|h-h_L\|\to0$. Thus
\[
(Tu)_m=\int_\D e_m h\sigma\,d\mu=\int_\D e_m\bar h\,d\mu=\overline{u_m}=u_m .
\]
Finally,
\eqref{eq:forms} holds for finitely supported $a$ by orthonormality and extends to all
$a\in\ell^2(\NN)$ by the continuity of the three forms.
\end{proof}

By Lemmas~\ref{lem:transfer} and~\ref{lem:T}, the functions $f\in A^2_0(P_N)$ correspond
to the coefficient vectors $a\perp u$ (as $u$ is real,
$\sum a_nu_n=\langle a,u\rangle$), and
\begin{equation}\label{eq:kappaT}
\kappa(P_N)=\sup_{0\ne a\perp u}\frac{|a^{\tr}Ta|}{\|a\|^2}.
\end{equation}
Thus we must show $|a^{\tr}Ta|\le c\|a\|^2$ for $a\perp u$. The zeroth coordinate is
eliminated with the help of $u$ (Lemma~\ref{lem:upper}); the remaining coordinates are
controlled by the matrix $S$ of Section~\ref{sec:schur}, together with a positivity
property of $T$ (Lemma~\ref{lem:lower}). By \eqref{eq:Tpattern}, $T$ is a weighted Hankel
matrix: apart from the factor $\sqrt{(m+1)(n+1)}$, its entries depend only on $m+n$.

\section{The moments}\label{sec:moments}
Throughout this section
\begin{equation}\label{eq:phiI}
\varphi(t):=t^{s-1}(1-t)^{-2s},\qquad I(x):=\int_x^1\varphi(t)\,dt
\qquad(0<t<1,\ 0\le x\le1).
\end{equation}
Both exponents of $\varphi$ exceed $-1$, so $\varphi$ is integrable and
$0\le I(x)\le I(0)<\infty$. Let
\begin{equation}\label{eq:M}
K(\xi):=\frac{1}{(\xi-\frac12)(\xi+\frac12)}=\frac{1}{\xi-\frac12}-\frac{1}{\xi+\frac12}
\quad(\xi>\tfrac12),\qquad
M_k:=\frac{N\,d_k}{c}\quad(k\in\NN).
\end{equation}
We will often use that, by \eqref{eq:sc},
\begin{equation}\label{eq:sinc}
\frac{\sin(2\pi s)}{\pi}=c\,(1-2s).
\end{equation}

\subsection{Euler's integral}
The constant $c$ enters the proof through a single classical identity, which we state in
the form in which it is used.

\begin{lemma}[Euler's integral]\label{lem:euler}
For $0<\alpha<1$,
\begin{equation}\label{eq:euler}
\int_0^1 t^{\alpha-1}(1-t)^{-\alpha}\,dt=\frac{\pi}{\sin(\pi\alpha)} .
\end{equation}
\end{lemma}
\begin{remark}\label{rem:euler}
The left side of \eqref{eq:euler} is Euler's beta integral
$\mathrm{B}(\alpha,1-\alpha)=\Gamma(\alpha)\Gamma(1-\alpha)$ \cite[(5.12.1)]{DLMF}, so
Lemma~\ref{lem:euler} is equivalent to Euler's reflection formula
$\Gamma(\alpha)\Gamma(1-\alpha)=\pi/\sin(\pi\alpha)$ \cite[(5.5.3)]{DLMF}. Equivalently,
after the substitution $t=y/(1+y)$, it is the classical integral
$\int_0^\infty y^{\alpha-1}(1+y)^{-1}\,dy=\pi/\sin(\pi\alpha)$, which follows from the
residue theorem on a keyhole contour. Only the integral form \eqref{eq:euler} is used
below, and the Gamma function itself is not needed. In
the proof of Lemma~\ref{lem:moments}, \eqref{eq:euler} with $\alpha=2s$ fixes the
normalization of the Taylor coefficients of $h$ against the beta integrals. Since
$\pi/\sin(2\pi s)=\bigl(c(1-2s)\bigr)^{-1}$ by \eqref{eq:sinc}, this is exactly the
place where the sharp constant $c=\sin\omega_N/\omega_N$ appears: it produces the factor
$c$ in the density $\rho$ below, and hence the normalization $M_k=Nd_k/c$ for which the
moment bound \eqref{eq:Mbounds} has constant one.
\end{remark}

\subsection{The moment representation}
The positive measure in \eqref{eq:rho} below serves two purposes. It gives the
factorization of the residue blocks in Proposition~\ref{prop:S} and the positivity on
the residue-zero subspace in Lemma~\ref{lem:lower}. A pointwise estimate for its density
supplies the moment bound used in the Schur test.

\begin{lemma}\label{lem:moments}
The function
\begin{equation}\label{eq:rhodef}
\rho(x):=\frac{c(1-2s)}{N}\,x^{s-1}(1-x)^{2s}\,I(x)\qquad(0<x<1)
\end{equation}
is positive and integrable, and
\begin{equation}\label{eq:rho}
d_k=\int_0^1x^k\rho(x)\,dx\qquad(k\in\NN).
\end{equation}
Moreover
\begin{equation}\label{eq:Mbounds}
0<M_k\le K(k+2s)\qquad(k\ge1).
\end{equation}
\end{lemma}

\begin{proof}
\emph{Step 1: coefficients of $h$.} By the binomial series,
$(1-w)^{-2s}=\sum_{j\ge0}b_jw^j$ for $|w|<1$, where
\[
b_0=1,\qquad b_j=\frac{2s(2s+1)\cdots(2s+j-1)}{j!}\quad(j\ge1),\qquad\text{so}\qquad
b_{j+1}=\frac{j+2s}{j+1}\,b_j .
\]
Hence $h(z)=\sum_{j\ge0}b_jz^{Nj}$. For $j\in\NN$ put
\[
E_j:=\int_0^1t^{j+2s-1}(1-t)^{-2s}\,dt,
\]
which is finite because $j+2s>0$ and $-2s>-1$. Integration by parts, followed by
$(1-t)^{1-2s}=(1-t)^{-2s}-t\,(1-t)^{-2s}$, gives
\[
\begin{aligned}
E_{j+1}=\int_0^1t^{j+2s}(1-t)^{-2s}\,dt
&=\frac{j+2s}{1-2s}\int_0^1t^{j+2s-1}(1-t)^{1-2s}\,dt\\
&=\frac{j+2s}{1-2s}\,(E_j-E_{j+1});
\end{aligned}
\]
the boundary term $\bigl[-t^{j+2s}(1-t)^{1-2s}/(1-2s)\bigr]_0^1$ vanishes because
$j+2s>0$ and $1-2s>0$. Since $(1-2s)+(j+2s)=j+1$, this gives
$E_{j+1}=\frac{j+2s}{j+1}E_j$, the same recursion as for $b_j$.
Therefore $b_j=E_j/E_0$. Lemma~\ref{lem:euler} with $\alpha=2s\in(0,1)$ gives
$E_0=\pi/\sin(2\pi s)$, and \eqref{eq:sinc} yields
\begin{equation}\label{eq:bj}
b_j=c(1-2s)\int_0^1t^{j+2s-1}(1-t)^{-2s}\,dt\qquad(j\in\NN).
\end{equation}

\emph{Step 2: a representation formula.} By \eqref{eq:polar} with $m=Nj$, $n=Nl$, we
have $\int_\D z^{Nj}\overline{z^{Nl}}\,d\mu=\delta_{jl}/(Nj+1)$. Since the partial sums
of $h=\sum_lb_lz^{Nl}$ converge in $L^2(\mu)$, it follows that
$\int_\D z^{Nj}\bar h\,d\mu=b_j/(Nj+1)$. Together with \eqref{eq:bj} and
$\int_0^1(tv^N)^j\,dv=t^j/(Nj+1)$, this gives, for every polynomial
$p(w)=\sum_jp_jw^j$,
\begin{equation}\label{eq:rep}
\int_\D p(z^N)\,\bar h\,d\mu=\sum_jp_j\frac{b_j}{Nj+1}
=c(1-2s)\int_0^1t^{2s-1}(1-t)^{-2s}\int_0^1p(tv^N)\,dv\,dt .
\end{equation}
Both sides of \eqref{eq:rep} are continuous with respect to uniform convergence of $p$
on $\overline\D$, because $\bar h\in L^1(\mu)$ and $t^{2s-1}(1-t)^{-2s}$ is integrable.
The function $p_k(w):=w^k(1-w)^{2s}$ (principal branch) is continuous on $\overline\D$
and holomorphic in $\D$. It is therefore the uniform limit on $\overline\D$ of its dilates
$p_k(rw)$, $r\uparrow1$, each of which is a uniform limit of its Taylor polynomials.
Hence \eqref{eq:rep} holds for $p=p_k$. Since $p_k(z^N)=z^{Nk}/h(z)$, its left side is
$\int_\D z^{Nk}\sigma\,d\mu=d_k$.

\emph{Step 3: the density.} In the double integral substitute $x:=tv^N$ for fixed $t$,
that is, $v=(x/t)^s$, $dv=s\,x^{s-1}t^{-s}\,dx$, $0<x<t$. The integrand is nonnegative,
so Tonelli's theorem allows the interchange of integrations and gives
\[
d_k=c(1-2s)\,s\int_0^1x^k\,x^{s-1}(1-x)^{2s}\int_x^1t^{s-1}(1-t)^{-2s}\,dt\,dx
=\int_0^1x^k\rho(x)\,dx .
\]
Clearly $\rho>0$, and $\rho$ is integrable because $\int_0^1\rho\,dx=d_0<\infty$. In
particular $d_k>0$ and $M_k>0$.

\emph{Step 4: a pointwise bound for $\rho$ and the bound for $M_k$.} The comparison
function below is chosen so that the remaining factor $1-x$ in the density produces a
difference of consecutive reciprocals after integration; these differences will
telescope along a row of the matrix. Put
$F(t):=\frac{1}{1-2s}\,t^{s-\frac12}(1-t)^{1-2s}$, so that $F(1)=0$. In computing $-F'$,
factor $t^{s-3/2}(1-t)^{-2s}$ out of the two product-rule terms; the remaining factor is
$(\tfrac12-s)(1-t)/(1-2s)+t=(1+t)/2$. Thus
\[
-F'(t)=t^{s-\frac32}(1-t)^{-2s}\,\frac{1+t}{2}\ \ge\ t^{s-1}(1-t)^{-2s}=\varphi(t)
\qquad(0<t<1)
\]
by $\frac{1+t}{2}\ge\sqrt t$. Integrating over $(x,1)$ gives $I(x)\le F(x)$, and
inserting this into \eqref{eq:rhodef},
\begin{equation}\label{eq:rhobound}
0<\rho(x)\le\frac cN\,x^{2s-\frac32}(1-x)\qquad(0<x<1).
\end{equation}
For $k\ge1$ we have $k+2s-\frac12>0$; multiplying \eqref{eq:rhobound} by $Nx^k/c$ and
integrating gives
$M_k\le\int_0^1x^{k+2s-\frac32}(1-x)\,dx=\frac{1}{k+2s-\frac12}-\frac{1}{k+2s+\frac12}
=K(k+2s)$.
\end{proof}

\section{Balancing the residue blocks}\label{sec:schur}
Let $S=(T_{mn})_{m,n\ge1}$ be the compression obtained by deleting row and column zero.
By \eqref{eq:Tpattern}, each residue class of indices modulo $N$ interacts with exactly
one other class, possibly itself. Within such a block the row and column indices
generally have different offsets. We use the common moment measure to replace these
offsets by their arithmetic mean before applying the following classical test
\cite{Schur}.

\begin{lemma}[Schur test]\label{lem:schur}
Let $B=(B_{mn})_{m,n\in J}$ be a symmetric matrix with nonnegative entries, $J$
countable, and let $w_n>0$ satisfy
\begin{equation}\label{eq:schurcond}
\sum_{n\in J}B_{mn}w_n\le w_m\qquad\text{for all }m\in J.
\end{equation}
Then $B$ defines a bounded operator on $\ell^2(J)$ with $\|B\|\le1$.
\end{lemma}

\begin{proof}
Let $a,b\in\ell^2(J)$. For all $m,n$,
$2|a_m||b_n|\le\frac{w_n}{w_m}|a_m|^2+\frac{w_m}{w_n}|b_n|^2$. Multiply by $B_{mn}$ and
sum over $m,n$. By \eqref{eq:schurcond}, and by the symmetry of $B$ for the second term,
\[
2\sum_{m,n}B_{mn}|a_m||b_n|\le\sum_m\frac{|a_m|^2}{w_m}\sum_nB_{mn}w_n
+\sum_n\frac{|b_n|^2}{w_n}\sum_mB_{nm}w_m\le\|a\|^2+\|b\|^2 .
\]
For nonzero $a,b$, replace them by $\lambda a$ and $b/\lambda$ with
$\lambda^2=\|b\|/\|a\|$; the left side is unchanged, and the right side becomes
$2\|a\|\,\|b\|$. Hence $\sum_{m,n}B_{mn}|a_m||b_n|\le\|a\|\,\|b\|$.
\end{proof}

\begin{proposition}\label{prop:S}
$\|S\|\le c$.
\end{proposition}

\begin{proof}
We first identify the entries coupling two residue classes. The common moment measure
expresses these entries as inner products of weighted monomials, which allows us to
average the two index shifts before applying the Schur test.

\emph{Step 1: one block.} Fix an input class $q\in\{1,\ldots,N\}$, where $N$ represents
zero modulo $N$. By \eqref{eq:Tpattern}, a column $n\equiv q$ can contribute only to rows
in the unique class $r\in\{1,\ldots,N\}$ with $r+q\equiv0\pmod N$. Write the row and
column indices as $m=r+Ni$ and $n=q+Nj$ with $i,j\in\NN$ (these are exactly the indices
$\ge1$ in the two classes), and put
\[
k:=\frac{r+q}{N},\qquad \alpha:=\frac{r+1}{N},\qquad \alpha':=\frac{q+1}{N}.
\]
Then $m+n=N(k+i+j)$, $m+1=N(i+\alpha)$ and $n+1=N(j+\alpha')$. Thus the block $B$ of
$S/c$ from class $q$ to class $r$ has entries
\begin{equation}\label{eq:residueblock}
B_{ij}=\frac{N}{c}\sqrt{(i+\alpha)(j+\alpha')}\,d_{k+i+j}
=\sqrt{(i+\alpha)(j+\alpha')}\,M_{k+i+j}\qquad(i,j\in\NN).
\end{equation}
Since $r+q\in\{N,2N\}$, $k\in\{1,2\}$. The mean shift
\[
\tau:=\frac{\alpha+\alpha'}{2}=\frac{k+2s}{2}
\]
therefore exceeds $\frac12$, even when one of $\alpha,\alpha'$ is small.

\emph{Step 2: the block as a product of two maps.} Fix a truncation index $L\ge0$ and
write $V=\mathbb{C}^{L+1}$ and $B_L:=(B_{ij})_{0\le i,j\le L}$. By \eqref{eq:rho} and
\eqref{eq:M}, the positive measure $d\nu(t):=(N/c)\,t^k\rho(t)\,dt$ on $(0,1)$ satisfies
\[
\int_0^1t^\ell\,d\nu(t)=M_{k+\ell}\qquad(\ell\in\NN).
\]
In particular $\nu$ has finite mass $M_k$, so every polynomial belongs to $L^2(\nu)$. For
$\gamma>0$ let $J_\gamma:V\to L^2(\nu)$ map a coefficient vector to a weighted polynomial,
\[
(J_\gamma x)(t):=\sum_{j=0}^Lx_j\sqrt{j+\gamma}\,t^j .
\]
Its adjoint $J_\gamma^*:L^2(\nu)\to V$, defined by
$\langle J_\gamma x,f\rangle_{L^2(\nu)}=\langle x,J_\gamma^*f\rangle_V$, is
\[
(J_\gamma^*f)_i=\sqrt{i+\gamma}\int_0^1t^if(t)\,d\nu(t)\qquad(0\le i\le L).
\]
For the $j$th coordinate vector $\varepsilon_j$, $J_{\alpha'}\varepsilon_j$ is the
monomial $\sqrt{j+\alpha'}\,t^j$, and
\[
(J_\alpha^*J_{\alpha'}\varepsilon_j)_i=\sqrt{(i+\alpha)(j+\alpha')}\int_0^1t^{i+j}\,d\nu(t)
=\sqrt{(i+\alpha)(j+\alpha')}\,M_{k+i+j}.
\]
These are the entries in \eqref{eq:residueblock}. Hence $B_L=J_\alpha^*J_{\alpha'}$.

\emph{Step 3: replacing the two shifts by their mean.} In the reverse order,
\[
(J_\gamma J_\gamma^*f)(t)=\int_0^1\Bigl[\sum_{j=0}^L(j+\gamma)(ty)^j\Bigr]f(y)\,d\nu(y).
\]
Since $(j+\alpha)+(j+\alpha')=2(j+\tau)$ term by term, we obtain the operator identity
\[
J_\alpha J_\alpha^*+J_{\alpha'}J_{\alpha'}^*=2J_\tau J_\tau^* .
\]
To turn this into a bound for $J_\alpha^*J_{\alpha'}$, define $Z:V\oplus V\to L^2(\nu)$ by
$Z(x,y):=J_\alpha x+J_{\alpha'}y$. Its adjoint is $Z^*f=(J_\alpha^*f,J_{\alpha'}^*f)$, so
\[
ZZ^*=2J_\tau J_\tau^*,\qquad
Z^*Z=\begin{pmatrix}J_\alpha^*J_\alpha&J_\alpha^*J_{\alpha'}\\
J_{\alpha'}^*J_\alpha&J_{\alpha'}^*J_{\alpha'}\end{pmatrix}.
\]
Put $C:=\|Z\|^2=\|ZZ^*\|$. For every $\eta\in V\oplus V$,
$0\le\langle Z^*Z\eta,\eta\rangle=\|Z\eta\|^2\le C\|\eta\|^2$, so the eigenvalues of the
Hermitian matrix $Z^*Z$ lie in $[0,C]$ and those of $Z^*Z-\frac C2\Id$ lie in
$[-\frac C2,\frac C2]$. Subtracting $\frac C2\Id$ does not change the off-diagonal
blocks. Applying $Z^*Z-\frac C2\Id$ to $(0,y)$ and taking the first component gives
$J_\alpha^*J_{\alpha'}y$. Therefore, using $\|A^*A\|=\|A\|^2=\|AA^*\|$ for bounded
operators $A$ between Hilbert spaces,
\[
\|B_L\|=\|J_\alpha^*J_{\alpha'}\|\le\frac C2=\|J_\tau J_\tau^*\|=\|J_\tau^*J_\tau\|.
\]

\emph{Step 4: the balanced block and the assembly of the classes.} The computation of
Step~2 with $J_\tau$ in place of both maps shows that $H:=J_\tau^*J_\tau$ has the
entries $H_{ij}=\sqrt{(i+\tau)(j+\tau)}\,M_{k+i+j}$, which are symmetric and positive.
Choose $w_j:=(j+\tau)^{-1/2}$. Since $k+i+j\ge1$ and $k+2s=2\tau$, the bound
\eqref{eq:Mbounds} gives
\[
\sum_{j=0}^LH_{ij}w_j=\sqrt{i+\tau}\sum_{j=0}^LM_{k+i+j}
\le\sqrt{i+\tau}\sum_{j=0}^LK(i+j+2\tau).
\]
For $\xi=i+2\tau$ the telescoping form of $K$ in \eqref{eq:M} gives
$\sum_{j=0}^LK(\xi+j)=(\xi-\frac12)^{-1}-(\xi+L+\frac12)^{-1}$. Dropping the last term
bounds the row sum by $\sqrt{i+\tau}/(i+2\tau-\frac12)\le(i+\tau)^{-1/2}=w_i$, because
$\tau\ge\frac12$. Lemma~\ref{lem:schur} gives $\|H\|\le1$, and Step~3 gives
$\|B_L\|\le1$ for every $L$.

For finitely supported vectors $x,y$, choose $L$ beyond both supports. Then $y^*Bx$
equals the corresponding pairing with $B_L$ and hence has absolute value at most
$\|x\|\,\|y\|$. Since finitely supported sequences are dense in $\ell^2$, the full block
$B$ is bounded with $\|B\|\le1$. Finally decompose an input $x=\sum_{q=1}^Nx^{(q)}$
according to the residue classes of its indices. Each $(S/c)x^{(q)}$ is supported in the
class complementary to $q$; these output classes are distinct for distinct $q$, and the
bound just proved applies to each block. Therefore
\[
\|(S/c)x\|^2=\sum_{q=1}^N\|(S/c)x^{(q)}\|^2\le\sum_{q=1}^N\|x^{(q)}\|^2=\|x\|^2 .
\]
This proves $\|S\|\le c$.
\end{proof}

\section{Proof of Theorem~\ref{thm:main}}\label{sec:proof}
Proposition~\ref{prop:S} bounds the form on the coordinate hyperplane $a_0=0$, whereas the
polygon problem imposes $a\perp u$. Since $u_0=1$, every vector of the latter hyperplane
is moved into the former by adding a multiple of $u$. The eigenvalue $1$ of this direction
gives the sign needed for the upper bound.

\begin{lemma}\label{lem:upper}
$a^*Ta\le c\|a\|^2$ for every $a\in\ell^2(\NN)$ with $a\perp u$.
\end{lemma}

\begin{proof}
Let $v:=a-a_0u$; then $v_0=0$ since $u_0=1$. In expanding $v^*Tv$, the mixed terms vanish
because $a^*Tu=a^*u=0$ and $u^*Ta=(Tu)^*a=0$, and the remaining term from $u$ is
$|a_0|^2u^*Tu=|a_0|^2\|u\|^2$. The same expansion with the identity in place of $T$ gives
\[
v^*Tv=a^*Ta+|a_0|^2\|u\|^2,\qquad\|v\|^2=\|a\|^2+|a_0|^2\|u\|^2 .
\]
Writing $v'=(v_n)_{n\ge1}$ and using $v_0=0$, Proposition~\ref{prop:S} gives
$v^*Tv=(v')^*Sv'\le c\|v\|^2$. Hence
$a^*Ta\le c\|a\|^2-(1-c)|a_0|^2\|u\|^2\le c\|a\|^2$, as $c<1$.
\end{proof}

\begin{remark}\label{rem:whylower}
The same reduction does not give the lower bound. For $a\perp u$ and $v=a-a_0u$, the
estimate $v^*Tv\ge-c\|v\|^2$ and the two identities in the preceding proof only yield
$a^*(T+c\Id)a\ge-(1+c)|a_0|^2\|u\|^2$, which permits negative values when $a_0\ne0$. We
therefore treat separately the residue class containing the zeroth coordinate. On this
class the moment representation gives positivity, while the complementary classes lie in
the range of the Schur estimate.
\end{remark}

\begin{lemma}\label{lem:lower}
$a^*Ta\ge-c\|a\|^2$ for every $a\in\ell^2(\NN)$.
\end{lemma}

\begin{proof}
Let $E$ be the closed span of the coordinate vectors with indices $n$ such that $N\mid n$,
including $n=0$. By \eqref{eq:Tpattern}, $E$ and $E^\perp$ are invariant under $T$. For
finitely supported $a\in E$, by \eqref{eq:Tpattern} and \eqref{eq:rho},
\[
a^*Ta=\sum_{j,l}\overline{a_{Nj}}\,a_{Nl}\sqrt{(Nj+1)(Nl+1)}\,d_{j+l}
=\int_0^1\Bigl|\sum_j\sqrt{Nj+1}\,a_{Nj}\,x^j\Bigr|^2\rho(x)\,dx ,
\]
which is nonnegative.
The inequality extends to every $a\in E$: for the coordinate truncations $a_L$ of $a$,
the difference of the two form values is at most
$\|T\|(\|a_L\|+\|a\|)\|a_L-a\|\to0$. On $E^\perp$ the zeroth coordinate vanishes, so the
form of $T$ coincides there with that of $S$, and it is bounded below by $-c$ by
Proposition~\ref{prop:S}. Since the decomposition $\ell^2(\NN)=E\oplus E^\perp$ reduces
$T$, we obtain $a^*Ta\ge-c\|a\|^2$ for all $a$.
\end{proof}

Lemmas~\ref{lem:upper} and~\ref{lem:lower} concern the Hermitian form $a^*Ta$. To pass to
the complex bilinear form $a^{\tr}Ta$ in \eqref{eq:kappaT}, we use both inequalities to
control the operator norm on the invariant subspace $u^\perp$.

\begin{proof}[Proof of Theorem~\ref{thm:main}]
For $a\perp u$, self-adjointness gives $\langle Ta,u\rangle=\langle a,Tu\rangle
=\langle a,u\rangle=0$, so $T$ restricts to a self-adjoint operator on $u^\perp$. By
Lemmas~\ref{lem:upper} and~\ref{lem:lower}, the spectrum of $T|_{u^\perp}$ lies in
$[-c,c]$; hence $\|Ta\|\le c\|a\|$ for $a\perp u$. By the Cauchy--Schwarz inequality,
$|a^{\tr}Ta|=|\langle Ta,\bar a\rangle|\le\|Ta\|\,\|a\|\le c\|a\|^2$ for $a\perp u$, and
\eqref{eq:kappaT} gives $\kappa(P_N)\le c$. Conversely $\kappa(P_N)\ge\kess=c$ by
\cite[Thm.~3.3 and (1.5)]{CCDL} and \eqref{eq:betakappa}, or directly by the corner trial functions
of \cite{Liu}. Thus $\kappa(P_N)=c$, and \eqref{eq:betakappa} gives \eqref{eq:main}.
\end{proof}

\begin{remark}\label{rem:final}
(a) For the square, the certified lower bound $\beta(P_4)\ge0.426245$ of \cite{Liu} lies
$6.2\cdot10^{-6}$ below the exact value $\sqrt{1/2-1/\pi}=0.4262512332\ldots$. This
measures the sharpness of the verified method, which applies to general polygons, where
no closed form is available.

(b) The argument uses the rotational symmetry of $P_N$ twice: in the sparsity pattern
\eqref{eq:Tpattern} and in the positivity on $E$. For the rectangle
$(0,1)\times(0,\frac12)$, which has the same corners as the square, $\kappa>\kess$
\cite[Sect.~5.1, (5.3)]{CCDL}; so $\kappa=\kess$ does not follow from the corner angles alone.
\end{remark}

\section{Non-attainment of the infimum}\label{sec:attainment}
For the square, Horgan and Payne conjectured that the quadratic conjugate harmonic pair
$(2x_1x_2,\,x_2^2-x_1^2)$ is extremal, which amounts to $\Gamma=5/2$
\cite[(6.38)--(6.39)]{HP}. Stoyan observed that the pair
$(\operatorname{Im}z^6,\operatorname{Re}z^6)$ gives the larger quotient $377/146$ and
derived the upper bound for $\beta$ from the continuous spectrum \cite[p.~249]{Stoyan};
Costabel and Dauge discuss the square problem in \cite[Sect.~7, (7.2)--(7.3)]{CD}.
Theorem~\ref{thm:main} identifies $\beta(P_N)^2$ with the bottom of the essential
spectrum, so no Cosserat eigenvalue lies below it. This alone does not exclude an
eigenvalue at the threshold itself. Since $\beta_q^2=(\Div\Delta^{-1}\nabla q,q)$ for a unit
pressure $q$, where $\beta_q$ denotes the supremum in \eqref{eq:beta} for fixed $q$
\cite[(1.5)]{CCDL}, such an eigenvalue would be the same as a pressure attaining the
infimum. The slack in the moment majorant \eqref{eq:rhobound} excludes this.

\begin{corollary}\label{cor:attain}
No nonzero pressure in $L^2_0(P_N)$ attains the infimum in \eqref{eq:beta}. Equivalently,
$\beta(P_N)^2$ is not an eigenvalue of the Cosserat operator $\Div\Delta^{-1}\nabla$ on
$L^2_0(P_N)$.
\end{corollary}

\begin{proof}
\emph{Strict matrix bounds.} In the proof of \eqref{eq:rhobound}, $(1+t)/2>\sqrt t$ for
$0<t<1$, so $I(x)<F(x)$ and \eqref{eq:rhobound} is strict on $(0,1)$. By continuity
there is a continuous $\phi\ge0$, $\phi\not\equiv0$, supported in $[\frac14,\frac12]$,
such that $\widetilde\rho:=\rho+\phi$ still satisfies \eqref{eq:rhobound}. The proof of
Proposition~\ref{prop:S} uses only that the $d_k$ are moments of a positive measure that
satisfy \eqref{eq:Mbounds}; hence the matrix $\widetilde S$ formed with the moments of
$\widetilde\rho$ satisfies $\|\widetilde S\|\le c$. The entries of $S$ are nonnegative, and
each positive entry is strictly smaller than the corresponding entry of $\widetilde S$.
For $x=(x_n)_{n\ge1}\ne0$ and $w:=(|x_n|)_{n\ge1}$ we obtain
$|x^*Sx|\le w^*Sw<w^*\widetilde Sw\le c\|x\|^2$ if $w^*Sw>0$, and $|x^*Sx|=0<c\|x\|^2$
otherwise. With this strict compression bound, the proofs of Lemmas~\ref{lem:upper}
and~\ref{lem:lower} give
\begin{equation}\label{eq:strictform}
-c\|a\|^2<a^*Ta<c\|a\|^2\qquad(0\ne a\perp u);
\end{equation}
in Lemma~\ref{lem:upper} the case $a_0\ne0$ is strict already because $c<1$.

\emph{Strict norm bound.} Let $A:=T|_{u^\perp}$. Then $\|A\|\le c$, and by
\eqref{eq:strictform} neither $c$ nor $-c$ is an eigenvalue of $A$. If $\|Aa\|=c\|a\|$,
then $\langle(c^2-A^2)a,a\rangle=0$ for the positive operator $c^2-A^2$, so
$(c^2-A^2)a=0$ by the Cauchy--Schwarz inequality for positive forms; that is,
$(c-A)(c+A)a=0$. Hence first $(c+A)a=0$ and then $a=0$. Thus $\|Ta\|<c\|a\|$ for
$0\ne a\perp u$. As in the proof of Theorem~\ref{thm:main}, this gives
$|\int_{P_N}f^2\,dA|<c\|f\|^2$ for $0\ne f\in A^2_0(P_N)$, and therefore
\begin{equation}\label{eq:strict}
\|\operatorname{Re}f\|^2=\frac12\Bigl(\|f\|^2+\operatorname{Re}\int_{P_N}f^2\,dA\Bigr)
<\frac{1+c}{2}\|f\|^2\qquad(0\ne f\in A^2_0(P_N)).
\end{equation}

\emph{Passage to pressures.} Write $X:=L^2_0(P_N)$ (real-valued) and
$Dv:=(\Div v,\curl v)$ with $\curl v:=\partial_1v_2-\partial_2v_1$. Integration by parts
gives $\|Dv\|=\|\nabla v\|$ on $H^1_0(P_N)^2$, so $D$ is an isometry into $X^2$ with
closed range $\mathcal R$. Testing against $Dv$, $v\in C_c^\infty(P_N)^2$, shows that
$(p,\eta)\in\mathcal R^\perp$ if and only if $p+i\eta\in A^2_0(P_N)$: the Cauchy--Riemann
equations hold in the sense of distributions, and Weyl's lemma gives holomorphy. Let $Q$
be the orthogonal projection onto $\mathcal R^\perp$. For a unit pressure $q\in X$,
$(q,\Div v)=\langle(q,0),Dv\rangle_{X^2}$, so $\beta_q$ is the norm of the projection of
$(q,0)$ onto $\mathcal R$. By Pythagoras,
\[
\beta_q^2=1-\|Q(q,0)\|^2 .
\]
Thus $\beta_q$ is small exactly when $(q,0)$ is close to a pair
$(\operatorname{Re}f,\operatorname{Im}f)$ with $f\in A^2_0(P_N)$. Write $Q(q,0)=(p,\eta)$
and $f:=p+i\eta$, so that $\|f\|=\|Q(q,0)\|$ and
$\|Q(q,0)\|^2=\langle(q,0),Q(q,0)\rangle=(q,p)\le\|p\|$. If $f\ne0$, \eqref{eq:strict}
gives $\|p\|<\sqrt{(1+c)/2}\,\|Q(q,0)\|$, hence $\|Q(q,0)\|<\sqrt{(1+c)/2}$; this is
trivial if $f=0$. Therefore $\beta_q^2>(1-c)/2=\beta(P_N)^2$ by Theorem~\ref{thm:main}
and \eqref{eq:betakappa}.
\end{proof}

\begin{remark}[Minimizing sequences]\label{rem:minseq}
The infimum is nevertheless approached by pressures concentrating at any prescribed
vertex $z_0$, using the classical corner powers \cite{Friedrichs1937}; compare the
mean-corrected corner functions of \cite[Lemmas~2.8--2.9]{Liu} and the singular sequences
of \cite[Sect.~3.3]{CCDL}. Let $\zeta$ be a complex coordinate centred at $z_0$ with the
inward bisector as positive real axis. For $0<\varepsilon<\frac12$ put
$F_\varepsilon:=\zeta^{-1+\varepsilon}$, let $f_\varepsilon\in A^2_0(P_N)$ be $F_\varepsilon$
minus its mean, and put $q_\varepsilon:=\operatorname{Re}f_\varepsilon/\|\operatorname{Re}f_\varepsilon\|$.
On the sector $P_N\cap\{|\zeta|<R\}$, with $R>0$ small, the squared norms of
$F_\varepsilon$ and $\operatorname{Re}F_\varepsilon$ are
$R^{2\varepsilon}/(2\varepsilon)$ times $\omega_N$ and
$\frac{\omega_N}2+\frac{\sin((1-\varepsilon)\omega_N)}{2(1-\varepsilon)}$, respectively,
while all other contributions stay bounded. Hence
$\|\operatorname{Re}f_\varepsilon\|^2/\|f_\varepsilon\|^2\to(1+c)/2$. Testing $Q(q_\varepsilon,0)$
against the unit vector
$(\operatorname{Re}f_\varepsilon,\operatorname{Im}f_\varepsilon)/\|f_\varepsilon\|\in\mathcal R^\perp$
gives $\beta_{q_\varepsilon}^2\le1-\|\operatorname{Re}f_\varepsilon\|^2/\|f_\varepsilon\|^2\to(1-c)/2$,
which equals $\beta(P_N)^2$ by Theorem~\ref{thm:main}. The mass of $q_\varepsilon$ outside any
fixed neighbourhood of $z_0$ tends to zero, so $q_\varepsilon\rightharpoonup0$. Minimizing
sequences are not unique, and no claim is made about their general structure.
\end{remark}

\begin{remark}[Comparison with rectangles]\label{rem:rect}
The passage to pressures in the proof of Corollary~\ref{cor:attain} uses no property
of $P_N$, and on every bounded planar domain $\Om$ it gives the following. The infimum in \eqref{eq:beta}
is attained if and only if the supremum in \eqref{eq:kappa} is attained. Every
minimizing pressure is then of the form
$q=\operatorname{Re}f/\|\operatorname{Re}f\|$, where $f$ attains \eqref{eq:kappa} and is
normalized by $\int_\Om f^2\,dA=\kappa(\Om)\|f\|^2$; in particular $q$ is harmonic.
Indeed, if $\beta_q=\beta(\Om)$ for a unit pressure $q$, then
$\|Q(q,0)\|^2=(1+\kappa)/2$, and the chain $\|Q(q,0)\|^2=(q,p)\le\|p\|
\le\sqrt{(1+\kappa)/2}\,\|Q(q,0)\|$ must hold with equality throughout. Conversely, if $f$
attains \eqref{eq:kappa} with this normalization, testing as in Remark~\ref{rem:minseq} gives
$\beta_q^2\le1-\|\operatorname{Re}f\|^2/\|f\|^2=(1-\kappa)/2$.

Attainment occurs whenever $\kappa(\Om)>\kess$. Then $\beta(\Om)^2$ lies below the
essential spectrum of the Cosserat operator \cite[Thm.~3.3]{CCDL}, and the bottom of the
spectrum of a bounded self-adjoint operator that lies below the essential spectrum is an
isolated eigenvalue of finite multiplicity \cite[Sect.~VII.3]{ReedSimon}. For the
rectangles $\Om_r:=(0,1)\times(0,r)$, $0<r\le1$, we have $\kess=2/\pi$. The strict
inequality $\kappa(\Om_r)>2/\pi$ is known for $r\le0.53127$ from the explicit bound
\cite[Sect.~5.1, (5.3)]{CCDL}, and for $r\in\{\frac9{16},\frac58\}$ from verified
enclosures \cite[Prop.~7.4 and Table~4]{Liu}. For $r=\frac58$ these enclosures give the
gap $\frac12-\frac1\pi-\beta(\Om_{5/8})^2\ge4.6\cdot10^{-5}$. Together with
Theorem~\ref{thm:main} and Corollary~\ref{cor:attain}, the extremal problem therefore
changes type between $r=\frac58$ and the square $r=1$. For the rectangles just listed,
$\beta$ is attained by a harmonic pressure; for the square it is not attained,
and minimizing sequences can concentrate at a vertex. For $r\in\{\frac34,\frac78\}$ the
enclosures of \cite{Liu} do not decide the question. We do not know whether the set of
$r$ with $\kappa(\Om_r)>2/\pi$ is an interval.

The corner exponent connects the two regimes. For $0<\sigma<\frac12-\frac1\pi$, the
characteristic equation $(1-2\sigma)\sin(\lambda\pi/2)=\lambda$ of a right angle
\cite[(3.1)]{CCDL} has a unique root $\lambda_1(\sigma)\in(0,1)$. A Cosserat
eigenfunction with eigenvalue $\sigma$ has velocity in $H^{1+s}$ for every
$s<\lambda_1(\sigma)$ \cite[(3.2)]{CCDL}. Hence the associated pressure $\sigma^{-1}\Div u$ lies in $H^s$ for
$s<\lambda_1(\sigma)$, and its leading corner singularity is homogeneous of degree
$\lambda_1(\sigma)-1$ \cite[Sect.~3.2]{CCDL}. Since $\sin x/x=1-x^2/6+O(x^4)$, we have
$\lambda_1(\sigma)\sim\frac2\pi\bigl(6\pi(\frac12-\frac1\pi-\sigma)\bigr)^{1/2}\to0$ as
$\sigma\uparrow\frac12-\frac1\pi$. Evaluating $\lambda_1$ at the endpoints of the
enclosures of \cite[Table~4]{Liu} gives $\lambda_1(\beta(\Om_r)^2)\in[0.475,0.477]$ for
$r=\frac12$ and $\lambda_1(\beta(\Om_r)^2)\in[0.018,0.078]$ for $r=\frac58$. As the
eigenvalue approaches the threshold, the leading singularity of the eigen-pressure thus
approaches the corner powers $\zeta^{-1+\varepsilon}$ of
Remark~\ref{rem:minseq}. At the threshold no eigenfunction remains, and only the
concentrating sequences survive.

This has two computational consequences. First, near the threshold the eigen-pressures have very low Sobolev regularity, which
makes discretizations converge slowly; see \cite[Sect.~5.1]{CCDL}. Second, for regular polygons $\beta^2$ is not an isolated
eigenvalue. A posteriori lower bounds for $\beta$ whose validity assumes such a spectral
gap \cite{Gallistl21} therefore do not apply to these domains. Verified lower bounds that
do not assume a gap, as in \cite{Liu}, remain valid.
\end{remark}

\section*{Acknowledgments}
The proof was developed in cooperation with generative AI, which was also used in
preparing the manuscript. The author has checked all
arguments and takes full responsibility for the content of this paper.

\end{document}